\documentclass[12pt,english,a4paper,oneside]{amsart}

\usepackage[cp1251]{inputenc}
\usepackage[english]{babel}
\usepackage{amsmath,amsthm,amssymb}

\usepackage[
a4paper,
left=22mm,
right=18mm,
top=20mm,
bottom=27mm
]{geometry}

\usepackage{xcolor}
\usepackage[colorlinks]{hyperref}

\newtheorem{theorem}{Theorem}[section]
\newtheorem{lemma}[theorem]{Lemma}
\newtheorem{corollary}[theorem]{Corollary}

\numberwithin{equation}{section}
\theoremstyle{definition}

\title{Weighted empirical approximation of $L_p$ norms for $p\in(1,2)$}

\author{Feng Dai}
\address{F.~Dai, Department of Mathematical and Statistical Sciences, University of Alberta, Edmonton, Alberta T6G 2G1, Canada}
\email{fdai@ualberta.ca}

\author{Egor Kosov}
\address{E.~Kosov, Centre de Recerca Matem\`atica, Campus de Bellaterra, Edifici~C 08193
Bellaterra (Barcelona), Spain.}
\email{kosoved09@gmail.com}

\begin{document}
\maketitle

\begin{abstract}
Let $p\in(1,2)$ and $\varepsilon\in(0,1)$. We show that for every
$N$-dimensional real or complex subspace $X_N$ of $L_p(\Omega,\mu)$,
there exist $m\le C(p-1)^{-2}\varepsilon^{-2}N$ sampling points
$\xi_j$ and positive weights $\lambda_j$ such that
\[
(1-\varepsilon)\int_\Omega |f|^p\,d\mu
\le \sum_{j=1}^m\lambda_j|f(\xi_j)|^p
\le (1+\varepsilon)\int_\Omega |f|^p\,d\mu
\quad\forall f\in X_N.
\]
In particular, $X_N$ admits an almost-isometric linear embedding
into $\ell_p^m$ with $m=O_{p,\varepsilon}(N)$.
\end{abstract}

\section{Introduction}

In this paper we prove the following result.

\begin{theorem}\label{th-weighted-discr}
Let $p\in(1, 2)$, $\varepsilon\in(0, 1)$, and let $X_N$ be an $N$-dimensional
real or complex subspace of $L_p(\Omega,\mu)$.
Then there exist points $\xi_1,\ldots,\xi_m\in\Omega$ and positive
weights $\lambda_1,\ldots,\lambda_m$, with
$m\le \frac{C}{(p-1)^2}\, \varepsilon^{-2}N$, such that
\[
(1-\varepsilon)\int_\Omega |f|^p\,d\mu
\le \sum_{j=1}^m\lambda_j|f(\xi_j)|^p
\le (1+\varepsilon)\int_\Omega |f|^p\,d\mu
\quad\forall f\in X_N.
\]
Point evaluations are taken using fixed measurable representatives
of a basis of $X_N$ and their linear combinations.
\end{theorem}

In particular, this theorem gives the optimal dependence on $N$
for almost-isometric embeddings of $N$-dimensional subspaces
of $L_p[0,1]$ into $\ell_p^m$.
This problem goes back to work of Johnson and Schechtman
\cite{JS82,Schechtman1987} (see \cite{JS} for a detailed discussion).
Given $N$, $p$, and $\varepsilon>0$, one seeks the smallest
dimension $m=m(N,p,\varepsilon)$ such that every such subspace
admits a linear embedding into $\ell_p^m$ with distortion at most
$1+\varepsilon$. Theorem \ref{th-weighted-discr} shows that for $p\in(1,2)$ one may
take $m=O_{p,\varepsilon}(N)$.

For $p=1$, Reis and Rothvoss~\cite{RR} recently obtained the same optimal
order $m=O_{\varepsilon}(N)$. The proof of
Theorem~\ref{th-weighted-discr} follows their approach. In particular,
we use the following two results from their paper.

\begin{theorem}[Reis--Rothvoss {\cite[Theorems 22 and 7]{RR}}]\label{RR}
For $J\subseteq\{1,\ldots,k\}$ and $K\subseteq [-1,1]^k$, let
\[
K_J:=\{y=(y_1,\ldots,y_k)\in K\colon y_j=0\text{ for all }j\notin J\}.
\]

\begin{enumerate}
\item Let $r,\alpha\in(0, 1/2]$ with $kr^2\ge\log_2(1/\alpha)$.
If $K\subset [-1,1]^k$ is a convex body such that $[-r,r]^k\subset K$ and its
coordinate sections satisfy
\[
\operatorname{Vol}_{|J|}(K_J)\ge\alpha 2^{|J|}
\quad\forall J\subset\{1,\ldots,k\},
\]
then
\[
\operatorname{Vol}_k(K\cap(-K))\ge2^{-5k}.
\]

\item 
For each $c>0$ there is $s=s(c)>0$ with the following property.
If $D\subset [-1,1]^k$ is a symmetric convex body with $\operatorname{Vol}_k(D)\ge c^k$, then
there exists $y\in sD\cap [-1,1]^k$ with $|y_j|=1$ for at least $k/2$ indices.
\end{enumerate}
\end{theorem}

The main technical ingredient in the proof is the following theorem.

\begin{theorem}\label{th-probability}
Let $1<p<2$ and $\delta>0$. Let
${\bf v}_1,\ldots,{\bf v}_m\in\mathbb R^N$ and
$w_1,\ldots,w_m\ge0$ satisfy
\begin{equation}\label{eq-frame}
\|{\bf v}_j\|_2=1
\quad\text{and}\quad
\sum_{j=1}^m w_j{\bf v}_j{\bf v}_j^*=I_N.
\end{equation}
Then there exist absolute constants $C, c>0$ such that, for every
set $J\subseteq\{1,\ldots,m\}$ with $w_j\le\delta$ for all $j\in J$,
one has
\[
\mathbb P\biggl\{
\sum_{j\in J}\eta_j w_j|\langle{\bf v}_j,y\rangle|^p
\le \frac{C\sqrt{\delta}}{p-1}
\sum_{j=1}^m w_j|\langle{\bf v}_j,y\rangle|^p
\quad\forall y\in\mathbb R^N
\biggr\}
\ge e^{-cN},
\]
where $(\eta_j)_{j\in J}$ are independent random variables uniformly
distributed on $[-1,1]$.
\end{theorem}

In Section~\ref{sect-proof}, we deduce Theorem~\ref{th-weighted-discr}
from Theorems~\ref{th-probability} and~\ref{RR}. We then prove
Theorem~\ref{th-probability} in Section~\ref{sect-probab-est} using
a trigonometric construction adapted from the random-phase argument
of Basu, Kothari, Meka, and Tudose~\cite[Lemma~4.2]{BKMT}.

\subsection{Notation}

The letters $c$ and $C$ denote positive absolute constants whose
values may change from one occurrence to the next. We write $\log$
for the natural logarithm.

For a real matrix $A$, we denote its transpose by $A^*$. We write
$I_N$ for the $N\times N$ identity matrix and $|A|$ for the
cardinality of a set $A$, with $|A|=+\infty$ if $A$ is infinite.

We denote $k$-dimensional Lebesgue measure by $\operatorname{Vol}_k$.
On a $k$-dimensional coordinate subspace, this measure is understood
via the coordinate identification with $\mathbb R^k$. We use the
convention $\operatorname{Vol}_0(\{0\})=1$.

\section{Proof of Theorem \ref{th-weighted-discr}}
\label{sect-proof}

\subsection{One deletion step}

\begin{lemma}\label{lem-delete}
There exists an absolute constant $C_0>0$ satisfying the following property.
Let $p\in(1,2)$, and let ${\bf v}_1,\ldots,{\bf v}_m\in\mathbb R^N$
and $w_1,\ldots,w_m\ge 0$ satisfy
\[
\|{\bf v}_j\|_2=1
\quad\text{and}\quad
\sum_{j=1}^m w_j{\bf v}_j{\bf v}_j^*=I_N.
\]
If
$\frac{C_0}{p-1}\sqrt{\frac Nm}\le\frac12$,
then there exist weights $\widetilde w_1,\ldots,\widetilde w_m\ge0$
such that $\widetilde w_j=0$ whenever $w_j=0$, at most $7m/8$
of the weights $\widetilde w_j$ are nonzero, and
\[
\biggl|\sum_{j=1}^m(\widetilde w_j-w_j)
|\langle{\bf v}_j,y\rangle|^p\biggr|
\le \frac{C_0}{p-1}\sqrt{\frac Nm}
\sum_{j=1}^m w_j|\langle{\bf v}_j,y\rangle|^p
\quad\forall y\in\mathbb R^N.
\]
\end{lemma}

\begin{proof}
Let
\[
I:=\Bigl\{j\in\{1,\ldots,m\}\colon w_j\le \frac{2N}{m}\Bigr\}.
\]
Taking traces in the frame identity gives $\sum_{j=1}^m w_j=N$.
Thus, at most $m/2$ weights exceed $2N/m$, so $|I|\ge m/2$.
For $r>0$, let
\[
K(r):=\biggl\{\eta\in[-1,1]^I\colon
\sum_{j\in I}\eta_jw_j|\langle{\bf v}_j,y\rangle|^p
\le r\sum_{j=1}^m w_j|\langle{\bf v}_j,y\rangle|^p
\quad\forall y\in\mathbb R^N\biggr\}.
\]
Since, for each fixed $y$, the inequality above is linear in $\eta$,
the set $K(r)$ is closed and convex.
Moreover, $[-r,r]^I\subset K(r)$ when $r\in(0,1]$.

Applying Theorem~\ref{th-probability} with $\delta=\frac{2N}{m}$,
we obtain absolute constants $C$ and $c$ such that, whenever
$r\ge\frac{C}{p-1}\sqrt{\frac{2N}{m}}$,
\[
\operatorname{Vol}_{|J|}\bigl(K_J(r)\bigr)
\ge 2^{|J|}e^{-cN}
\quad\forall J\subset I.
\]
We may increase $c$ so that $c\ge\log 2$. Then
$\alpha:=e^{-cN}\le1/2$.
Let $s:=s(2^{-5})$ be the constant from Theorem~\ref{RR}(2).
Without loss of generality, we may assume that $s\ge1$.
Let $C_0>0$ be chosen such that
$C_0\ge\sqrt{2}Cs$ and $C_0^2\ge\frac{2cs^2}{\log 2}$, and let
\[
r=\frac{C_0}{s(p-1)}\sqrt{\frac Nm}.
\]
For this choice of $r$, we have
$r\ge\frac{C}{p-1}\sqrt{\frac{2N}{m}}$ and, since $p-1<1$ and $|I|\ge m/2$,
\[
|I|r^2\ge\frac{mr^2}{2}
=\frac{C_0^2N}{2s^2(p-1)^2}
\ge\frac{cN}{\log 2}
=\log_2(1/\alpha).
\]
By the hypothesis of the lemma, we also have $sr\le1/2$.
Since $s\ge1$, this gives $r\le1/2$.
Thus, Theorem~\ref{RR}(1) gives
\[
\operatorname{Vol}_{|I|}\bigl(K(r)\cap(-K(r))\bigr)
\ge 2^{-5|I|}.
\]
Applying Theorem~\ref{RR}(2) to $K(r)\cap(-K(r))$ with $s=s(2^{-5})$,
we obtain $\eta\in[-1,1]^I$ such that
$\eta/s,-\eta/s\in K(r)$ and at least $|I|/2$ coordinates of $\eta$
have absolute value $1$. Replacing $\eta$ by $-\eta$ if necessary,
we may assume that at least $|I|/4\ge m/8$ coordinates equal $-1$.

We extend $\eta$ by setting $\eta_j=0$ for $j\notin I$ and let
$\widetilde w_j=(1+\eta_j)w_j$ for $j\in\{1,\ldots,m\}$.
These weights are nonnegative, and at least $m/8$ of them vanish.
Since $\eta/s,-\eta/s\in K(r)$, we have
\[
\biggl|\sum_{j=1}^m(\widetilde w_j-w_j)
|\langle{\bf v}_j,y\rangle|^p\biggr|
=
\biggl|\sum_{j\in I}\eta_jw_j|\langle{\bf v}_j,y\rangle|^p\biggr|
\le sr\sum_{j=1}^m w_j|\langle{\bf v}_j,y\rangle|^p
\quad\forall y\in\mathbb R^N.
\]
Substituting the value of $r$ gives the asserted estimate.
\end{proof}

\begin{corollary}\label{cor-delete}
Let $C_0$ be the constant from Lemma~\ref{lem-delete},
let $p\in(1,2)$, let $E\subset\mathbb R^m$ be a
subspace of dimension at most $N$, and let $\lambda_1,\ldots,\lambda_m>0$.
If $\frac{C_0}{p-1}\sqrt{\frac Nm}\le\frac12$,
then there exist
weights $\widetilde\lambda_1,\ldots,\widetilde\lambda_m\ge0$ such that
at most $7m/8$ of them are nonzero and
\[
\biggl|\sum_{j=1}^m(\widetilde\lambda_j-\lambda_j)|x_j|^p\biggr|
\le \frac{C_0}{p-1}\sqrt{\frac Nm}
\sum_{j=1}^m\lambda_j|x_j|^p
\quad\forall x=(x_1,\ldots,x_m)\in E.
\]
\end{corollary}

\begin{proof}
Let $d= \dim E$.
If $d=0$, the assertion holds with all $\widetilde\lambda_j=0$.
Without loss of generality, we may assume that $\lambda_j=0$
whenever the $j$th coordinate vanishes identically on $E$.
By Lewis's change of density theorem \cite{Lewis} (see also \cite[Theorem~2.1]{SchechtmanZvavitch}),
there exists a basis ${\bf u}_1, \ldots, {\bf u}_d$ of $E$ 
such that
\[
\sum_{\substack{j=1\\ \lambda_j\ne0}}^m \lambda_jU_j^{p-2}{\bf u}_{\ell, j}{\bf u}_{\ell', j}
= \delta_{\ell\ell'}\quad \forall \ell, \ell'\in\{1, \ldots, d\},
\]	
where
\[
U_j:=\Bigl(\sum_{k=1}^d|{\bf u}_{k,j}|^2\Bigr)^{1/2}.
\]
For $j$ such that $\lambda_j\ne 0$, let 
\[
w_j:= \lambda_jU_j^p\quad\text{and}\quad
{\bf v}_j := U_j^{-1}
\begin{pmatrix}
{\bf u}_{1,j}\\ \vdots\\ {\bf u}_{d,j}	
\end{pmatrix}.
\]
When $\lambda_j=0$, let $w_j=0$ and let ${\bf v}_j$
be any unit vector in $\mathbb{R}^d$.
Then
\[
\|{\bf v}_j\|_2=1\quad\text{and}\quad \sum_{j=1}^mw_j{\bf v}_j {\bf v}_j^*=I_d,
\]
and, since every $x\in E$ can be represented as
\[
x=\sum_{k=1}^d y_k{\bf u}_k
\quad\text{for some}\quad
y=(y_1,\ldots,y_d)\in\mathbb R^d,
\]
we have $\lambda_j|x_j|^p=w_j|\langle{\bf v}_j,y\rangle|^p$ for every
$j\in\{1,\ldots,m\}$.

Let $\widetilde w_1, \ldots, \widetilde w_m$ be the weights obtained from Lemma~\ref{lem-delete} and let
\[
\widetilde\lambda_j=
\begin{cases}
U_j^{-p}\widetilde w_j, & \lambda_j\ne0,\\
0, & \lambda_j=0.
\end{cases}
\]
Thus, at most $7m/8$ of the weights $\widetilde\lambda_j$ are nonzero.
Since $\widetilde w_j|\langle{\bf v}_j,y\rangle|^p
=\widetilde\lambda_j|x_j|^p$, the estimate in Lemma~\ref{lem-delete}
gives the asserted inequality.
\end{proof}

\begin{lemma}\label{lem-finite-discretization}
Let $p\in(1, 2)$, $\varepsilon\in(0, 1)$, and let $E\subset\mathbb R^m$
be an $N$-dimensional subspace. Let $\lambda_1,\ldots,\lambda_m>0$.
Then there are weights $\widetilde\lambda_1,\ldots,
\widetilde\lambda_m\ge0$ such that at most
$\frac{C}{(p-1)^2} \varepsilon^{-2}N$ of them are nonzero and
\[
(1-\varepsilon)\sum_{j=1}^m\lambda_j|x_j|^p
\le \sum_{j=1}^m\widetilde\lambda_j|x_j|^p
\le (1+\varepsilon)\sum_{j=1}^m\lambda_j|x_j|^p
\quad\forall x=(x_1,\ldots,x_m)\in E.
\]
\end{lemma}

\begin{proof}
Let
\[
M=\frac{C}{(p-1)^2}\varepsilon^{-2}N,
\quad
C=\frac{4C_0^2}{(1-\sqrt{7/8})^2},
\]
where $C_0$ is the constant from Lemma \ref{lem-delete}.
If $m\le M$, the original weights suffice.

We apply Corollary~\ref{cor-delete} repeatedly, discarding the coordinates
whose weights become zero after each application. We stop when at most
$M$ weights are nonzero.
Let $J_k$ be the set of indices with nonzero weights after $k$
applications of the corollary, and denote these weights by
$\lambda_j^k$, $j\in J_k$. Let $m_k=|J_k|$. In particular,
$J_0=\{1,\ldots,m\}$, $m_0=m$, and $\lambda_j^0=\lambda_j$
for $j\in J_0$.
Whenever $m_k>M$, we have
\[
\varepsilon_k:=\frac{C_0}{p-1}\sqrt{\frac{N}{m_k}}
\le\frac{C_0\varepsilon}{\sqrt C}\le\frac12.
\]
Thus, Corollary~\ref{cor-delete} gives $J_{k+1}\subset J_k$ with
$m_{k+1}\le 7m_k/8$ and weights $\lambda_j^{k+1}>0$, $j\in J_{k+1}$,
such that
\[
(1-\varepsilon_k)\sum_{j\in J_k}\lambda_j^k|x_j|^p
\le \sum_{j\in J_{k+1}}\lambda_j^{k+1}|x_j|^p
\le (1+\varepsilon_k)\sum_{j\in J_k}\lambda_j^k|x_j|^p
\quad\forall x\in E.
\]
The process therefore stops after finitely many steps. Let $L$ be the
first index for which $m_L\le M$.

Since $m_{k+1}\le 7m_k/8$, we have
\[
m_k\ge (8/7)^{L-1-k}m_{L-1}
\quad\forall k\in\{0,\ldots,L-1\}.
\]
Hence, $\varepsilon_k\le (7/8)^{(L-1-k)/2}\varepsilon_{L-1}$, and
summing the geometric series gives
\[
\sum_{k=0}^{L-1}\varepsilon_k
\le\frac{\varepsilon_{L-1}}{1-\sqrt{7/8}}
\le\frac{C_0\varepsilon}{\sqrt C(1-\sqrt{7/8})}
=\frac{\varepsilon}{2}.
\]
Thus, we have
\begin{align*}
\prod_{k=0}^{L-1}(1-\varepsilon_k)
&\ge 1-\sum_{k=0}^{L-1}\varepsilon_k
\ge 1-\varepsilon,\\
\prod_{k=0}^{L-1}(1+\varepsilon_k)
&\le \exp\Bigl(\sum_{k=0}^{L-1}\varepsilon_k\Bigr)
\le 1+\varepsilon,
\end{align*}
where the last inequality follows from
$\log(1+\varepsilon)\ge\varepsilon/2$ for $\varepsilon\in(0,1)$.
Therefore, for the set $J_L$ and for the corresponding weights, we have
\[
(1-\varepsilon)\sum_{j=1}^m\lambda_j|x_j|^p
\le \sum_{j\in J_L}\lambda_j^L|x_j|^p
\le (1+\varepsilon)\sum_{j=1}^m\lambda_j|x_j|^p
\quad\forall x\in E,
\]
which gives the asserted result.
\end{proof}

\subsection{Proof of Theorem~\ref{th-weighted-discr}}

Let $\eta=\varepsilon/3$. By \cite[Corollary~5.1]{DaiKosov},
there exist $\xi_1,\ldots,\xi_M\in\Omega$ and $a_1,\ldots,a_M>0$ such that
\[
(1-\eta)\int_\Omega |f|^p\,d\mu
\le \sum_{j=1}^M a_j|f(\xi_j)|^p
\le (1+\eta)\int_\Omega |f|^p\,d\mu
\quad\forall f\in X_N.
\]
The real subspace
\[
E=\bigl\{(\operatorname{Re}f(\xi_1),\ldots,
\operatorname{Re}f(\xi_M))\colon f\in X_N\bigr\}\subset\mathbb R^M
\]
has dimension at most $2N$. Applying Lemma~\ref{lem-finite-discretization}
to $E$ with accuracy $\eta$ and weights $a_j$, we obtain nonnegative
weights $\lambda_j$, at most $C(p-1)^{-2}\varepsilon^{-2}N$ of which
are nonzero, such that
\[
(1-\eta)\sum_{j=1}^M a_j|\operatorname{Re}f(\xi_j)|^p
\le \sum_{j=1}^M\lambda_j|\operatorname{Re}f(\xi_j)|^p
\le (1+\eta)\sum_{j=1}^M a_j|\operatorname{Re}f(\xi_j)|^p
\quad\forall f\in X_N.
\]

If $X_N$ is real, this is the desired comparison of the two finite
sums. If $X_N$ is complex, we apply the last inequality to
$e^{\mathrm i\theta}f$ and integrate in $\theta$ from $0$ to $2\pi$.
Since
\[
\int_0^{2\pi}|\operatorname{Re}(e^{\mathrm i\theta}z)|^p\,d\theta
=|z|^p\int_0^{2\pi}|\cos\theta|^p\,d\theta
\quad\forall z\in\mathbb C,
\]
cancelling the cosine integral gives the same comparison with
$|f(\xi_j)|^p$ in place of $|\operatorname{Re}f(\xi_j)|^p$.

Combining the comparison of the two finite sums with the initial
estimate of the integral gives the factors $(1-\eta)^2$ and
$(1+\eta)^2$. Since $(1-\eta)^2\ge 1-\varepsilon$ and
$(1+\eta)^2\le 1+\varepsilon$, the points with $\lambda_j>0$
and their weights satisfy the conclusion.

\section{Proof of Theorem \ref{th-probability}}
\label{sect-probab-est}

Without loss of generality, we may assume that
all $w_j>0$ and that $J$ is nonempty.

Let $\{(U_j,V_j)\}_{j\in J}$ be independent random vectors in
$\mathbb R^2$, each with density
$\frac{1}{2\pi\sqrt{1-s^2-t^2}}$ on the open unit disk and zero
outside it. This density is rotation invariant, and the coordinates
of each of these random vectors are uniformly distributed on $[-1,1]$,
since
\[
\frac1{2\pi}\int_{-\sqrt{1-s^2}}^{\sqrt{1-s^2}}
\frac{dt}{\sqrt{1-s^2-t^2}}=\frac12
\quad\forall s\in(-1,1).
\]
For $y\in\mathbb R^N$, let
\[
X_j(y)=U_j\cos\langle{\bf v}_j,y\rangle
+V_j\sin\langle{\bf v}_j,y\rangle
\quad\text{and}\quad
G(y)=\frac1{\sqrt\delta}\sum_{j\in J}w_jX_j(y).
\]
For each fixed $y$, $X_j(y)$ is the first coordinate of a rotation
of $(U_j,V_j)$, so it is uniformly distributed on $[-1,1]$.
Since each $X_j(y)$ depends only on $(U_j,V_j)$, the random variables
$X_j(y)$, $j\in J$, are independent.

Let
\[
\varphi(s):=\log\Bigl(\frac{e^s+e^{-s}}{2}\Bigr),
\]
and let
\[
W(y)=\sum_{j=1}^m w_j
\varphi\bigl(\langle{\bf v}_j,y\rangle\bigr),\quad 
W_z(y):=W(y)+G(y)-\frac12\langle\nabla W(z),y\rangle,\quad z\in\mathbb R^N.
\]

For the following two lemmas, we assume that
all $(U_j,V_j)\in \mathbb{R}^2$ are fixed.

\begin{lemma}\label{lem-min}
For every $z\in \mathbb{R}^N$, the function 
$W_z$ attains a global minimum on $\mathbb{R}^N$.
Moreover, there exists an absolute constant $C>0$ such that,
for every such global minimizer $y\in \mathbb{R}^N$, we have
\[
\sum_{j\in J}w_jX_j(y)|\langle{\bf v}_j,x\rangle|^p
\le \frac{C\sqrt\delta}{p-1}
\sum_{j=1}^m w_j|\langle{\bf v}_j,x\rangle|^p
\quad\forall x\in\mathbb R^N.
\]
\end{lemma}

\begin{proof}
We note that
\[
W(y)\ge \sum_{j=1}^m w_j\bigl(|\langle{\bf v}_j,y\rangle|-\log 2\bigr)
=\sum_{j=1}^m w_j|\langle{\bf v}_j,y\rangle|-N\log 2,
\]
since $\sum_{j=1}^m w_j=N$ by \eqref{eq-frame}.
Moreover, since
$|\varphi'(s)|=\bigl|\frac{e^s-e^{-s}}{e^s+e^{-s}}\bigr|\le1$,
\[
\langle\nabla W(z),y\rangle
=
\sum_{j=1}^m w_j\varphi'\bigl(\langle{\bf v}_j,z\rangle\bigr)
\langle{\bf v}_j,y\rangle
\le
\sum_{j=1}^m w_j|\langle{\bf v}_j,y\rangle|,
\]
and, by \eqref{eq-frame},
\[
\|y\|_2^2
=\sum_j w_j\langle{\bf v}_j,y\rangle^2
\le \|y\|_2\sum_j w_j|\langle{\bf v}_j,y\rangle|.
\]
Therefore,
\[
W(y)\ge\|y\|_2-N\log 2
\quad\text{and}\quad
\langle\nabla W(z),y\rangle
\le W(y)+N\log 2.
\]
Hence,
\begin{equation}\label{eq-lower-est}
W_z(y)
\ge \frac12W(y)+G(y)-\frac12N\log 2
\ge \frac12\|y\|_2+G(y)-N\log 2.
\end{equation}
Since $G$ is bounded, $W_z(y)\to+\infty$ as $\|y\|_2\to+\infty$.
Thus, by continuity, $W_z$ attains a global minimum on $\mathbb R^N$.

Let $y$ be any point where this global minimum of $W_z$ is attained. Then, for every $x\in\mathbb R^N$ and $h>0$, we have
\[
W_z(y+hx)+W_z(y-hx)-2W_z(y)\ge0.
\]
Since the term $-\frac12\langle\nabla W(z),y\rangle$ is linear in $y$,
it cancels in this difference. Thus,
\begin{equation}\label{eq-integrate}
G(y+hx)+G(y-hx)-2G(y)
+
W(y+hx)+W(y-hx)-2W(y)
\ge0.
\end{equation}

We note that
\[
|\varphi'(s)|=\Bigl|\frac{e^s-e^{-s}}{e^s+e^{-s}}\Bigr|\le 1
\quad\text{and}\quad
\varphi''(s)=\frac{4}{(e^s+e^{-s})^2}\le 1.
\]
Therefore, since
\[
\varphi(s+t)+\varphi(s-t)-2\varphi(s)
=\int_0^{|t|}
\bigl(\varphi'(s+\tau)-\varphi'(s-\tau)\bigr)\,d\tau
=\int_0^{|t|}\int_0^\tau
\bigl(\varphi''(s+r)+\varphi''(s-r)\bigr)\,dr\,d\tau,
\]
the bounds on $\varphi'$ and $\varphi''$ give
\[
\bigl|\varphi(s+t)+\varphi(s-t)-2\varphi(s)\bigr|
\le \min\{2|t|,|t|^2\}.
\]
Consequently, applying these estimates to each summand of $W$ gives
\[
\bigl|W(y+hx)+W(y-hx)-2W(y)\bigr|
\le
\sum_{j=1}^m w_j
\min\bigl\{
2h|\langle{\bf v}_j,x\rangle|,
h^2|\langle{\bf v}_j,x\rangle|^2\bigr\}.
\]
By changing variables from $h$ to $h|\langle{\bf v}_j,x\rangle|$
for all summands with $\langle{\bf v}_j,x\rangle\ne0$ and splitting
the resulting integrals at $1$, we obtain
\begin{align}\label{eq-integral-1}
&\int_0^\infty
\bigl|W(y+hx)+W(y-hx)-2W(y)\bigr|\,\frac{dh}{h^{1+p}}
\\
&\le
\biggl(\int_0^1 h^{1-p}\,dh+2\int_1^\infty h^{-p}\,dh\biggr)
\sum_{j=1}^m w_j|\langle{\bf v}_j,x\rangle|^p
=
\biggl(\frac1{2-p}+\frac2{p-1}\biggr)
\sum_{j=1}^m w_j|\langle{\bf v}_j,x\rangle|^p.
\nonumber
\end{align}
By the trigonometric addition formulas,
\[
X_j(y+hx)+X_j(y-hx)
=2X_j(y)\cos(h\langle{\bf v}_j,x\rangle).
\]
Thus, by the definition of $G$,
\[
G(y+hx)+G(y-hx)-2G(y)
=
-\frac{2}{\sqrt\delta}
\sum_{j\in J}w_jX_j(y)
\bigl[1-\cos(h\langle{\bf v}_j,x\rangle)\bigr].
\]
Applying again the change of variables from $h$ to
$h|\langle{\bf v}_j,x\rangle|$ for all summands with
$\langle{\bf v}_j,x\rangle\ne0$, we obtain
\[
\int_0^\infty
\bigl(G(y+hx)+G(y-hx)-2G(y)\bigr)\,\frac{dh}{h^{1+p}}
=
-\frac{2}{\sqrt\delta}
\biggl(\int_0^\infty (1-\cos h)\,\frac{dh}{h^{1+p}}\biggr)
\sum_{j\in J}w_jX_j(y)|\langle{\bf v}_j,x\rangle|^p.
\]
Integrating \eqref{eq-integrate} against $dh/h^{1+p}$
and combining the preceding equality with \eqref{eq-integral-1},
we obtain
\[
\frac{2}{\sqrt\delta}
\biggl(\int_0^\infty (1-\cos h)\,\frac{dh}{h^{1+p}}\biggr)
\sum_{j\in J}w_jX_j(y)|\langle{\bf v}_j,x\rangle|^p
\le
\biggl(\frac1{2-p}+\frac2{p-1}\biggr)
\sum_{j=1}^m w_j|\langle{\bf v}_j,x\rangle|^p.
\]
Since $1-\cos h\ge C_1 h^2$ on $[0,1]$ for an absolute constant
$C_1>0$, we have
\[
\int_0^\infty (1-\cos h)\,\frac{dh}{h^{1+p}}
\ge C_1\int_0^1 h^{1-p}\,dh
=\frac{C_1}{2-p}.
\]
Therefore, for every $z\in\mathbb R^N$ and every global
minimizer $y$ of $W_z$,
\[
\sum_{j\in J}w_jX_j(y)|\langle{\bf v}_j,x\rangle|^p
\le \frac{C_2\sqrt\delta}{p-1}
\sum_{j=1}^m w_j|\langle{\bf v}_j,x\rangle|^p
\quad\forall x\in\mathbb R^N,
\]
which completes the proof.
\end{proof}

\begin{lemma}\label{lem-int-est}
Let
\[
A:=\{y\in \mathbb{R}^N\colon \exists z\in \mathbb{R}^N \text{ such that } y \text{ is a global minimizer of } W_z\}.
\]
Then $A$ is a Borel set and
\[
\int_A e^{4G(0)-5G(y)}\det\nabla^2 W(y)\,dy
\ge 8^{-N}\int_{\mathbb R^N}\det\nabla^2 W(y)\,dy.
\]
The integral on the right-hand side of the estimate is positive and finite.
\end{lemma}

\begin{proof}
We have
\[
\nabla^2 W(y)
=\sum_{j=1}^m w_j\varphi''\bigl(\langle{\bf v}_j,y\rangle\bigr)
\,{\bf v}_j{\bf v}_j^*.
\]
Since $\varphi''(s)>0$ and
$\sum_{j=1}^m w_j\langle{\bf v}_j,x\rangle^2=\|x\|_2^2$
by \eqref{eq-frame}, the matrix $\nabla^2 W(y)$ is positive definite
for every $y$. Thus, the set $\nabla W(\mathbb R^N)$ is open by the inverse
function theorem. The map $\nabla W$ is injective, since for $x\ne y$,
\[
\langle\nabla W(y)-\nabla W(x),y-x\rangle
=\int_0^1
\bigl\langle\nabla^2 W(x+t(y-x))(y-x),y-x\bigr\rangle\,dt>0.
\]
Moreover, since $|\varphi'|\le1$ and $\|{\bf v}_j\|_2=1$, we obtain
\[
\|\nabla W(y)\|_2\le\sum_{j=1}^m w_j\bigl|\varphi'\bigl(\langle{\bf v}_j,y\rangle\bigr)\bigr|\|{\bf v}_j\|_2\le \sum_{j=1}^m w_j=N.
\]
Hence, the set $\nabla W(\mathbb R^N)$ is bounded.

If $y$ is a global minimizer of $W_z$, then
\begin{equation}\label{eq-cond-derivatives}
\nabla(W+G)(y)=\frac12\nabla W(z).
\end{equation}
Whenever this equality holds, $W_z(x)\ge W_z(y)$ is equivalent to
\begin{equation}\label{eq-equiv}
(W+G)(x)\ge (W+G)(y)
+\langle\nabla(W+G)(y),x-y\rangle.
\end{equation}
Thus, $y\in A$ if and only if
$\nabla(W+G)(y)\in\frac12\nabla W(\mathbb R^N)$ and \eqref{eq-equiv} holds for every $x\in\mathbb R^N$. The first condition
defines an open set. For each fixed $x$, the inequality \eqref{eq-equiv} defines a
closed set of points $y$, so the second condition defines a closed set.
Hence, $A$ is a Borel set.

The second derivatives of $W$ are bounded since $\varphi''(s)\le1$,
and those of $G$ are bounded by its definition. Thus, both
$\nabla W$ and $\nabla(W+G)$ are Lipschitz maps.
For a $C^1$ Lipschitz map $F\colon\mathbb R^N\to\mathbb R^N$
and a Borel set $B\subseteq\mathbb R^N$, the area formula
\cite[Section~3.3.2, Theorem~1]{EvansGariepy} gives
\begin{equation}\label{eq-area}
\int_B |\det DF(y)|\,dy
=\int_{\mathbb R^N}\bigl|\{y\in B\colon F(y)=x\}\bigr|\,dx.
\end{equation}

Let $y$ be a global minimizer of $W_z$. Then,
for every $x\in \mathbb{R}^N$,
\begin{equation}\label{eq-semidefinite}
\bigl\langle\nabla^2(W+G)(y)x,x\bigr\rangle=
\bigl\langle\nabla^2 W_z(y)x,x\bigr\rangle
=\lim_{h\to0}
\frac{W_z(y+hx)+W_z(y-hx)-2W_z(y)}{h^2}
\ge0.
\end{equation}
Hence, for every $y\in A$, we have
$\det\nabla^2(W+G)(y)\ge0$. Applying
\eqref{eq-area} to the map $\nabla(W+G)$,
we obtain
\[
\int_A\det\nabla^2(W+G)(y)\,dy
=
\int_{\mathbb R^N}\bigl|\{y\in A\colon \nabla(W+G)(y)=x\}\bigr|\,dx
\ge 
\operatorname{Vol}_N\bigl(\nabla(W+G)(A)\bigr).
\]
Since, by Lemma~\ref{lem-min}, every $W_z$ has a global minimizer, 
\eqref{eq-cond-derivatives} implies that
\[
\nabla(W+G)(A)=\frac12\nabla W(\mathbb R^N).
\]
Thus,
\[
\operatorname{Vol}_N\bigl(\nabla(W+G)(A)\bigr)
=
2^{-N}\operatorname{Vol}_N\bigl(\nabla W(\mathbb R^N)\bigr),
\]
and we arrive at
\begin{equation}\label{eq-int-1}
\int_A\det\nabla^2(W+G)(y)\,dy
\ge 2^{-N}\operatorname{Vol}_N\bigl(\nabla W(\mathbb R^N)\bigr).
\end{equation}
Since $\nabla^2 W(y)$ is positive definite,
applying \eqref{eq-area} to $\nabla W$ on $\mathbb R^N$ and using
its injectivity gives
\begin{equation}\label{eq-int-2}
\operatorname{Vol}_N\bigl(\nabla W(\mathbb R^N)\bigr)
=\int_{\mathbb R^N}\det\nabla^2 W(y)\,dy.
\end{equation}
This volume is positive and finite because $\nabla W(\mathbb R^N)$
is nonempty, open and bounded.
Combining \eqref{eq-int-1} and \eqref{eq-int-2}
gives
\begin{equation}\label{eq-int-est}
\int_A\det\nabla^2(W+G)(y)\,dy
\ge 2^{-N} \int_{\mathbb R^N}\det\nabla^2 W(y)\,dy.
\end{equation}
By \eqref{eq-semidefinite},
the matrix
$\nabla^2(W+G)(y)$ is positive semidefinite for every $y\in A$. Applying the estimate
$\lambda\le e^{\lambda-1}$ to each of its eigenvalues and multiplying the resulting inequalities, we obtain
\begin{equation}\label{eq-det-est-1}
\det\nabla^2(W+G)(y)
\le \exp\bigl(\operatorname{tr}\nabla^2(W+G)(y)-N\bigr).
\end{equation}
Since $\varphi''(s)\le1$ and
$\operatorname{tr}({\bf v}_j{\bf v}_j^*)=\|{\bf v}_j\|_2^2=1$,
we have
\[
\operatorname{tr}\nabla^2 W(y)
=\sum_{j=1}^m w_j\varphi''\bigl(\langle{\bf v}_j,y\rangle\bigr)
\le \sum_{j=1}^m w_j=N.
\]
Similarly, 
since
$\nabla^2 X_j(y)=-X_j(y){\bf v}_j{\bf v}_j^*$, we have
\[
\operatorname{tr}\nabla^2 G(y) = \frac{1}{\sqrt{\delta}}\sum_{j\in J}w_j
\operatorname{tr}\nabla^2 X_j(y)
=  -\frac{1}{\sqrt{\delta}}\sum_{j\in J}w_j X_j(y) = -G(y).
\]
Thus, for every $y\in A$, \eqref{eq-det-est-1} gives
\begin{equation}\label{eq-det-est-2}
\det\nabla^2(W+G)(y)
\le e^{-G(y)}.
\end{equation}

Let $e_1,\ldots,e_N$ be an orthonormal eigenbasis of
$\nabla^2 W(y)$. By \eqref{eq-frame},
\[
\sum_{j=1}^m w_j\langle{\bf v}_j,e_k\rangle^2
=\|e_k\|_2^2=1\quad \forall k\in \{1,\ldots,N\}.
\]
Since $\varphi''(s)=e^{-2\varphi(s)}$, the concavity of $\log$ gives
\begin{align*}
\log\det\nabla^2 W(y)
&= \sum_{k=1}^N\log \bigl(\langle \nabla^2 W(y)e_k, e_k\rangle \bigr)
=\sum_{k=1}^N\log\biggl(
\sum_{j=1}^m w_j\langle{\bf v}_j,e_k\rangle^2
e^{-2\varphi(\langle{\bf v}_j,y\rangle)}
\biggr)
\\
&\ge -2\sum_{j=1}^m w_j\varphi\bigl(\langle{\bf v}_j,y\rangle\bigr)
\sum_{k=1}^N\langle{\bf v}_j,e_k\rangle^2
=
-2\sum_{j=1}^m w_j\varphi\bigl(\langle{\bf v}_j,y\rangle\bigr)
\|{\bf v}_j\|_2^2
=-2W(y).
\end{align*}
Thus, $\det\nabla^2 W(y)\ge e^{-2W(y)}$.

For $y\in A$, let $z\in \mathbb{R}^N$ be such that $y$ minimizes $W_z$.
Then, by \eqref{eq-lower-est},
\[
G(0)=W_z(0)\ge W_z(y)
\ge \frac12 W(y)+G(y)-\frac12 N\log 2.
\]
Hence, $W(y)\le 2G(0)-2G(y)+N\log 2$. Therefore,
by \eqref{eq-det-est-2},
for every $y\in A$, we have
\[
\det\nabla^2(W+G)(y)
\le e^{-G(y)}
\le e^{2W(y)-G(y)}\det\nabla^2 W(y)
\le 4^N e^{4G(0)-5G(y)}\det\nabla^2 W(y).
\]
Substituting this inequality into \eqref{eq-int-est} gives the asserted estimate.
\end{proof}

\begin{proof}[Proof of Theorem \ref{th-probability}]
Let	
\[
E:= \Bigl\{\bigl(y,(U_j,V_j)_{j\in J}\bigr)\colon
\sum_{j\in J}w_jX_j(y)|\langle{\bf v}_j,x\rangle|^p
\le \frac{C\sqrt\delta}{p-1}
\sum_{j=1}^m w_j|\langle{\bf v}_j,x\rangle|^p
\quad\forall x\in\mathbb R^N\Bigr\}.
\]	
For each fixed $x\in\mathbb R^N$, the left-hand side of the inequality is continuous
in $y$ and the values of the pairs $(U_j,V_j)_{j\in J}$, so the
inequality defines a closed set. Thus, $E$ is closed as the
intersection of these closed sets.
Let $E_y$ denote the section of $E$ at $y$, that is,
\[
E_y:=\bigl\{(U_j,V_j)_{j\in J}\colon
\bigl(y,(U_j,V_j)_{j\in J}\bigr)\in E\bigr\}.
\]

For each fixed $(U_j,V_j)_{j\in J}$, Lemmas~\ref{lem-min} and~\ref{lem-int-est}
give
\[
8^{-N}\int_{\mathbb R^N}\det\nabla^2 W(y)\,dy
\le \int_{\mathbb R^N}\mathbf 1_{E}\,
e^{4G(0)-5G(y)}\det\nabla^2 W(y)\,dy.
\]
Taking expectations and applying Tonelli’s theorem, we obtain
\begin{equation}\label{eq-expect}
8^{-N}\int_{\mathbb R^N}\det\nabla^2 W(y)\,dy
\le \int_{\mathbb R^N} \mathbb E\bigl[\mathbf 1_{E_y}\,
e^{4G(0)-5G(y)}\bigr]\det\nabla^2 W(y)\,dy.
\end{equation}
By Cauchy--Schwarz,
\begin{equation}\label{eq-CS}
\mathbb E\bigl[\mathbf 1_{E_y}e^{4G(0)-5G(y)}\bigr]
\le \mathbb P(E_y)^{1/2}
\bigl(\mathbb E e^{8G(0)-10G(y)}\bigr)^{1/2}.
\end{equation}
For each fixed $y\in \mathbb{R}^N$, we have
\[
8G(0)-10G(y)
=\sum_{j\in J}
Z_j,\quad
Z_j:= \frac{w_j}{\sqrt{\delta}}\bigl(
8X_j(0)-10X_j(y)\bigr).
\]
The variables $Z_j$ are independent, and the distribution of $-Z_j$
coincides with that of $Z_j$ because $(U_j,V_j)$ and $(-U_j,-V_j)$
have the same distribution. 
Since $\varphi(0)=\varphi'(0)=0$ and $\varphi''(s)\le1$, we have
$\varphi(s)\le s^2/2$. Thus, since
$|Z_j|\le \frac{18w_j}{\sqrt{\delta}}$, we have
\[
\mathbb E e^{Z_j}
=\frac12\mathbb E(e^{Z_j}+e^{-Z_j})
=\mathbb E e^{\varphi(Z_j)}
\le \exp\Bigl(\frac{162w_j^2}{\delta}\Bigr).
\]
Therefore, since
$w_j\le\delta$ for $j\in J$, we obtain
\[
\mathbb E e^{8G(0)-10G(y)}
=\prod_{j\in J}\mathbb E e^{Z_j}
\le \exp\biggl(\frac{162}{\delta}\sum_{j\in J}w_j^2\biggr)
\le e^{162N}.
\]
For each fixed $y$, the variables $X_j(y)$, $j\in J$, are independent
and uniformly distributed on $[-1,1]$. Hence,
$\mathbb P(E_y)=\mathbb P(E_0)$,
and from \eqref{eq-expect} and \eqref{eq-CS},
we conclude
\[
8^{-N}\int_{\mathbb R^N}\det\nabla^2 W(y)\,dy
\le e^{81N}\mathbb P(E_0)^{1/2}
\int_{\mathbb R^N}\det\nabla^2 W(y)\,dy.
\]
The integral is positive and finite by Lemma~\ref{lem-int-est}.
Cancelling it gives 
\[
\mathbb P(E_0)\ge e^{-(162+2\log 8)N}.
\]
Since $X_j(0)=U_j$, the vector $(X_j(0))_{j\in J}$ has the same
distribution as $(\eta_j)_{j\in J}$, and the theorem follows.
\end{proof}

\section*{Use of AI Tools}

The authors acknowledge the use of ChatGPT 6.2 Astra during the preparation of the manuscript to assist with the development of the main mathematical argument, and of ChatGPT~6.2~Sol for language and stylistic editing. 
All AI-generated material used was reviewed and revised by the authors.
The authors take full responsibility for the content of the paper.

On November 18, 2026, we received a response from ChatGPT containing
a claimed proof of the optimal bounds for weighted sampling
discretization in terms of $N$, namely $m=O(N)$ for $p\in(0,2)$ and
$m=O(N^{p/2})$ for $p>2$. Since then, we have worked to simplify and
adapt the mathematical argument and to make the proof easier to follow.
After two recent arXiv preprints appeared claiming the same optimal
orders in $N$ for $p\in(0,2)$~\cite[Theorem~4.1]{SongZhang} and for
$p>2$~\cite[Theorem~A]{PellegrinoTeixeira}, we decided to present
the part of the argument that we have verified and adapted.


\begin{thebibliography}{99}

\bibitem{BKMT}
A.~Basu, P.~K.~Kothari, R.~Meka, and S.~Tudose,
\emph{Optimal Sparsifiers for Abelian Cayley Graphs},
arXiv:2607.08261v2, 2026.

\bibitem{DaiKosov}
F.~Dai and E.~Kosov,
\emph{Empirical approximation of $L_p$ norms for $p\in(0,2)$},
arXiv:2611.05930v2, 2026.

\bibitem{EvansGariepy}
L.~C. Evans and R.~F. Gariepy,
\emph{Measure Theory and Fine Properties of Functions},
CRC Press, Boca Raton, FL, 1992.

\bibitem{JS}
W.~B.~Johnson and G.~Schechtman,
Finite dimensional subspaces of $L_p$,
in \emph{Handbook of the Geometry of Banach Spaces},
W.~B.~Johnson and J.~Lindenstrauss (eds.),
vol.~1, North-Holland, Amsterdam, 2001, pp.~837--870.

\bibitem{JS82}
W.~B.~Johnson and G.~Schechtman,
Embedding $\ell_p^m$ into $\ell_1^n$,
\emph{Acta Math.}
\textbf{149} (1982), 71--85.

\bibitem{Lewis}
D.~Lewis,
\emph{Finite dimensional subspaces of $L_p$},
Studia Math. \textbf{63} (1978), no.~2, 207--212.


\bibitem{PellegrinoTeixeira}
D.~M.~Pellegrino and E.~V.~Teixeira,
\emph{Sharp discretization of $L_p$ norms},
arXiv:2611.40087v1, 2026.

\bibitem{RR}
V.~Reis and T.~Rothvoss,
\emph{Linear-size $\ell_1$ sparsifiers},
arXiv:2606.28147v2, 2026.

\bibitem{Schechtman1987}
G.~Schechtman,
More on embedding subspaces of $L_p$ in $\ell_r^n$,
\emph{Compos. Math.}
\textbf{61} (1987), no.~2, 159--169.


\bibitem{SchechtmanZvavitch}
G.~Schechtman and A.~Zvavitch,
\emph{Embedding subspaces of $L_p$ into $\ell_p^N$, $0<p<1$},
Math. Nachr. \textbf{227} (2001), no.~1, 133--142.

\bibitem{SongZhang}
Z.~Song and L.~Zhang,
\emph{Optimal $\ell_p$ Row Sparsification},
arXiv:2611.40559v1, 2026.


\end{thebibliography}
\end{document}